\documentclass[a4paper,11pt,twoside]{article}
\usepackage[T1]{fontenc}
\usepackage{lmodern,amsmath,amssymb,amsthm}
\usepackage[width=160mm,height=245mm,centering,headheight=14pt,headsep=7mm]{geometry}
\usepackage{enumitem,needspace,fancyhdr}
\usepackage{titlesec}
\titlespacing*{\section}{0pt}{2ex}{1ex}
\usepackage{tikz}
\usetikzlibrary{arrows.meta,decorations.pathreplacing}
\usepackage[hidelinks,bookmarksnumbered,hyperfootnotes=false]{hyperref}
\hypersetup{
	pdftitle={A linear bound for a digraph splitting problem of Alon},
	pdfauthor={Pan Wang, Qinghou Zeng},
	pdfsubject={Minimum out-degree conditions for partitions of digraphs},
	pdfkeywords={digraph splitting, minimum out-degree, vertex partition, directed cycle}}
\newtheoremstyle{result}{5pt plus 1pt minus 1pt}{5pt plus 1pt minus 1pt}
{\itshape}{}{\bfseries}{.}{.5em}{}
\theoremstyle{result}
\newtheorem{theorem}{Theorem}
\newtheorem{lemma}[theorem]{Lemma}
\newtheorem{corollary}[theorem]{Corollary}
\DeclareMathOperator{\cl}{cl}
\newcommand{\out}[2]{N^+_{#1}(#2)}
\setlist[enumerate]{label=\textup{(\roman*)},leftmargin=2.4em,
	topsep=3pt,itemsep=2pt,parsep=0pt}
\allowdisplaybreaks[1]
\title{A linear bound for a digraph splitting problem of Alon}
\author{Pan Wang\footnotemark[1]\qquad Qinghou Zeng\footnotemark[2]}
\newcommand{\affiliation}{Center for Discrete Mathematics, Fuzhou University,
	Fujian, 350003, China}
\date{}
\makeatletter
\renewcommand{\maketitle}{%
	\thispagestyle{plain}%
	\begingroup
	\centering
	{\fontsize{15.8}{19}\selectfont\bfseries \@title\par}
	\vspace{8pt}
	{\large \@author\par}
	\vspace{5pt}
	{\small \affiliation\par}
	\endgroup
	\vspace{7pt}}
\makeatother

\begin{document}

	\begingroup
	\renewcommand{\thefootnote}{\fnsymbol{footnote}}
	\maketitle
	\footnotetext[1]{Email: \href{mailto:panwang_hfut@163.com}{panwang\_hfut@163.com}}
	\footnotetext[2]{Research supported by National Key R\&D Program of China
		(Grant No.~2023YFA1010202) and National Natural Science Foundation of China
		(Grant No.~12371342). Email: \href{mailto:zengqh@fzu.edu.cn}{zengqh@fzu.edu.cn}
		(Corresponding author)}
	\endgroup

	\begin{abstract}
		For a positive integer $k$, let $F(k,1)$ be the least integer $d$ such
		that the vertex set of every nonempty digraph of minimum out-degree at
		least $d$ can be partitioned into two nonempty sets inducing subdigraphs
		of minimum out-degrees at least $k$ and $1$, respectively. We prove
		that $\max\{4,2k-1\}\le F(k,1)\le 4k$ for $k\ge 2$, and present a polynomial-time
		algorithm for finding such a partition. In particular, for $k=2$, this answers a
		question of Alon.
	\end{abstract}


	\linespread{0.96}\selectfont
	\setlength{\abovedisplayskip}{6pt plus 2pt minus 2pt}
	\setlength{\belowdisplayskip}{6pt plus 2pt minus 2pt}
	\setlength{\abovedisplayshortskip}{1pt plus 1pt}
	\setlength{\belowdisplayshortskip}{4pt plus 1pt minus 1pt}
	\section{Introduction}\label{sec:intro}


	All digraphs are finite and have no loops or parallel arcs. Opposite
	arcs are allowed. All walks, paths and cycles are directed. For a
	digraph $D$, write $V=V(D)$ for its vertex set and $A(D)$ for its arc
	set. Denote by $\out{D}{v}$ the set of out-neighbours of $v$ and put
	$d_D^+(v)=|\out{D}{v}|$. For $V\ne\varnothing$, let $\delta^+(D)$ be
	the minimum out-degree of $D$. For $X\subseteq V$, write $D[X]$ for
	the subdigraph induced by $X$ and $D-X$ for $D[V\setminus X]$.

	For positive integers $d_1,\ldots,d_r$, let $F(d_1,\ldots,d_r)$ be
	the least integer $d$ such that every nonempty digraph $D$ with
	$\delta^+(D)\ge d$ admits a partition into nonempty sets
	\begin{equation}\label{eq:partition}
		V=V_1\sqcup\cdots\sqcup V_r,\qquad
		\delta^+(D[V_i])\ge d_i,\quad 1\le i\le r.
	\end{equation}
	If no such $d$ exists, put $F(d_1,\ldots,d_r)=\infty$.
	For $r=2$, we call a partition satisfying~\eqref{eq:partition}
	a \emph{$(d_1,d_2)$-partition}.
	In this notation, Alon~\cite{A06} asked which sequences
	$d_1,\ldots,d_r$ have a finite threshold and, in particular, whether
	$F(2,1)<\infty$.

	For undirected graphs, Thomassen~\cite{TG83} proved that the
	analogous threshold for prescribed minimum degrees $s$ and $t$ exists,
	and Stiebitz~\cite{S96} showed that it equals $s+t+1$.
	As Christoph, Petrova and Steiner~\cite{CPS25} observed, a
	construction of Alon~\cite{A84} shows that $s+t+1$ need not suffice
	for digraphs. Steiner~\cite{St24} gave counterexamples even when
	$s=t$. Stiebitz~\cite{S95} asked whether $F(s,t)$ is finite for
	all positive integers $s,t$. Alon~\cite{A96} considered equal
	degree requirements, in particular $F(2,2)$.
	Lichiardopol~\cite{L12} answered Stiebitz's question affirmatively
	for tournaments, as did Yang et al.~\cite{YBWW18} for multipartite
	tournaments with a fixed number of classes.
	For tournaments, Alon, Bang-Jensen and Bessy~\cite{ABB20} proved
	that minimum out-degree at least $2s+C\sqrt{s}$, with $C$ an absolute
	constant, guarantees a partition into two parts such that every vertex
	has at least $s$ out-neighbours in each part. The authors note that
	the proof also applies to semicomplete digraphs, in which each pair
	of distinct vertices is joined by at least one arc.

	For general digraphs, write $F_r(1)=F(1,\ldots,1)$ with $r$ entries.
	As Alon~\cite{A06} observed, this is also the minimum out-degree
	threshold for $r$ vertex-disjoint cycles.
	Bermond and Thomassen~\cite{BT81} conjectured that $F_r(1)=2r-1$.
	Thomassen~\cite{T83} proved that $F(1,1)=3$, and
	Lichiardopol, P\'or and Sereni~\cite{LPS09} established
	$F(1,1,1)=5$. For general $r$, Alon~\cite{A96} obtained the bound
	$F_r(1)\le64r$, which Buci\'c~\cite{B18} improved to $18r$.
	More recently, Bang-Jensen, G.~Wang and Y.~Wang~\cite{BJWW26}
	showed that $F_r(1)=(2+o(1))r$ as $r\to\infty$.
	Raising one of the two requirements in $F(1,1)$ to $2$ leads to
	Alon's question. Christoph, Petrova and Steiner~\cite{CPS25} showed
	that $F(2,1)<\infty$ implies $F(k,1)=\Theta(k)$ as $k\to\infty$.
	Bang-Jensen and Christiansen~\cite{BC18} proved that for each
	fixed $k\ge2$, deciding whether a digraph admits a $(k,1)$-partition
	is NP-complete.

	In this paper, we give the explicit bound $F(k,1)\le4k$ for every positive integer $k$, and present a polynomial-time algorithm for finding such a partition when $\delta^+(D)\ge4k$.

	\begin{theorem}\label{thm:split}
		Let $k$ be a positive integer and let $D$ be a nonempty digraph with
		$\delta^+(D)\ge 4k$. Then there exists a partition $V=R\sqcup B$ into
		two nonempty sets such that
		\begin{equation}\label{eq:split}
			\delta^+(D[R])\ge k,\qquad \delta^+(D[B])\ge 1.
		\end{equation}
		Given the adjacency lists of $D$, one can find such a partition in
		$O(|V|(|V|+|A(D)|))$ time.
	\end{theorem}

	Combining Theorem~\ref{thm:split} with the constructions in
	Section~\ref{sec:lower} gives the following bounds.

	\begin{corollary}\label{cor:bounds}
		We have
		\begin{equation}\label{eq:bounds}
			4\le F(2,1)\le 8,\qquad 2k-1\le F(k,1)\le 4k,\quad k\ge3.
		\end{equation}
	\end{corollary}

	A regular tournament of order $2k+3$ gives $F(k,1)\ge k+2$ and hence
	the lower bound in~\eqref{eq:bounds} for $k=2$. For $k\ge3$, both bounds
	in Corollary~\ref{cor:bounds} rely on the same criterion. If
	$\delta^+(D)\ge k$, then $D$ admits a $(k,1)$-partition if and only if
	it contains a cycle $C$ and a subdigraph $H$ with $\delta^+(H)\ge k$
	such that $V(C)\cap V(H)=\varnothing$.

	For the upper bound, we find such a pair whenever $\delta^+(D)\ge4k$.
	For the lower bound with $k\ge3$, we construct a digraph of constant
	out-degree $2k-2$ in which every cycle meets every subdigraph of minimum
	out-degree at least $k$. Its \emph{directed girth}, the length of a
	shortest cycle, can be any $g\ge k-1$.
	When $2\le g\le k-1$, the exact threshold for digraphs of directed
	girth $g$ is $k+g$. Taking $g=k-1$ gives the lower bound $2k-1$
	in~\eqref{eq:bounds}.

	\smallskip
	\noindent\textbf{Organization of the paper.}
	Section~\ref{sec:walks} proves the criterion and gives conditions under
	which at least four consecutive subwalks can be replaced by at most three.
	Section~\ref{sec:paths} constructs the paths needed for this replacement.
	In Section~\ref{sec:proof} we use them to prove Theorem~\ref{thm:split}.
	Section~\ref{sec:lower} proves Theorem~\ref{thm:lower} and completes
	the proof of Corollary~\ref{cor:bounds}. Section~\ref{sec:conseq}
	allows the degree bound to depend on the vertex (Corollary~\ref{cor:local})
	and shows that $F(d_1,\ldots,d_r)$ is
	finite if at most one $d_i$ exceeds $1$. Otherwise, its finiteness is
	equivalent to that of $F(2,2)$ (Corollary~\ref{cor:seq}).

	\section{A partition criterion and decompositions of closed walks}\label{sec:walks}

	Bang-Jensen and Christiansen~\cite{BC18} observed that for
	$r=2$ and sufficiently large $\delta^+(D)$, two disjoint induced
	subdigraphs with the required minimum out-degrees suffice. We give
	an explicit condition for $r$ parts.

	\begin{lemma}\label{lem:extend}
		Let $d_1,\ldots,d_r$ be positive integers and suppose that
		$\delta^+(D)\ge 1+\sum_{i=1}^r(d_i-1)$. If $U_1,\ldots,U_r$ are
		pairwise disjoint nonempty subsets of $V$ with $\delta^+(D[U_i])\ge d_i$
		for each $i$, then there is a partition \eqref{eq:partition} with
		$U_i\subseteq V_i$ for each $i$.
	\end{lemma}

	\begin{proof}
		Put $V_i=U_i$ for $1\le i\le r$. As long as possible, choose an unassigned
		vertex having at least $d_i$ out-neighbours in some $V_i$ with $i<r$
		and add it to $V_i$. Then add all remaining vertices to $V_r$. Each
		vertex $v$ added in the last step satisfies
		\[
		|\out{D}{v}\cap V_r|\ge d_D^+(v)-\sum_{i=1}^{r-1}(d_i-1)\ge d_r.
		\]
		The other vertices retain all their previous out-neighbours in their
		respective parts.
	\end{proof}

	Suppose that $\delta^+(D)\ge k$. In a $(k,1)$-partition $V=R\sqcup B$,
	the subdigraph $D[R]$ has minimum out-degree at least $k$, and $D[B]$
	contains a cycle. Conversely, if a cycle $C$ and a subdigraph $H$ with
	$\delta^+(H)\ge k$ are vertex-disjoint, apply Lemma~\ref{lem:extend}
	to $U_1=V(H)$ and $U_2=V(C)$. This proves the criterion in the introduction.

	If $\delta^+(D)\ge4k$, deleting a cycle of length at most $3k$ leaves
	a nonempty subdigraph of minimum out-degree at least $k$. A shortest
	cycle, however, can be arbitrarily long. Take $g\ge3$ disjoint sets of
	$4k$ vertices each, arranged cyclically, with all arcs from each set
	to the next and no others. A shortest cycle meets each set once.
	Deleting it costs each remaining vertex just one out-neighbour. This
	suggests bounding the loss at each vertex independently of the cycle length.

	Fix a positive integer $k$. Starting with $S\subseteq V$, repeatedly
	add an outside vertex with at least $k+1$ out-neighbours in the current
	set. A set $A\subseteq V$ is \emph{closed} under this rule if
	\begin{equation}\label{eq:closed}
		|\out{D}{u}\cap A|\le k,\quad u\in V\setminus A.
	\end{equation}
	For a proper closed set $A$, we have $\delta^+(D-A)\ge\delta^+(D)-k$.
	When no further vertex can be added, the resulting set is the
	\emph{closure} of $S$, denoted by $\cl(S)$. It is the least closed set
	containing $S$, since every closed set containing $S$ contains each
	vertex added. Every vertex of $\cl(S)$ can reach $S$ in $D[\cl(S)]$
	by following arcs to vertices already present when it was added.
	We allow paths of length zero.

	Every closed walk of positive length contains a cycle. We may therefore
	look for a closed walk disjoint from a subdigraph of minimum out-degree
	at least $k$. This allows us to take shortcuts that introduce repeated
	vertices.

	For a walk $P=(p_0,\ldots,p_\ell)$, let $S(P)=\{p_1,\ldots,p_\ell\}$
	be the set of heads of its arcs. In particular, $p_0\in S(P)$ precisely
	when $p_0$ occurs again in $P$. We consider decompositions of a closed
	walk $C$ into $t\ge1$ consecutive subwalks of positive length such that
	the heads of the arcs of each subwalk lie in a proper closed set. Write
	\begin{equation}\label{eq:decomp}
		C=P_0P_1\cdots P_{t-1},\quad
		P_i\colon x_{i-1}\longrightarrow x_i,\quad
		A_i=\cl(S(P_i))\ne V,\quad Z=V(C),
	\end{equation}
	with indices taken modulo $t$. The initial vertex $x_{i-1}$ need not
	lie in $A_i$. Since $C$ is closed, $Z=\bigcup_i S(P_i)$. Each vertex
	of $A_i$ can reach $x_i$ in $D[A_i]$ by first reaching $S(P_i)$ and
	then following a suffix of $P_i$ starting after its initial position.

	When $\delta^+(D)\ge4k$, we minimise $t$ over all decompositions
	of the form~\eqref{eq:decomp}. If $t=1$, then $Z\subseteq A_0$ and
	$\delta^+(D-A_0)\ge3k$. In Section~\ref{sec:proof} we use the following
	lemma to reduce $t$ whenever $D-Z$ contains no subdigraph of minimum
	out-degree at least $k$.

	\begin{lemma}\label{lem:shortcut}
		Let $C$ be as in~\eqref{eq:decomp} and $c\in S(P_i)$. Let $P$ be a walk
		from $c$ to $v$, possibly of length zero, with $\cl(S(P))\ne V$. If
		some $j\notin\{i,i+1,i+2\}$ satisfies
		\begin{equation}\label{eq:shortcut}
			\out{D}{v}\cap A_j\ne\varnothing,
		\end{equation}
		then there is a closed walk of positive length with a decomposition
		of the form~\eqref{eq:decomp} into fewer than $t$ subwalks.
	\end{lemma}

	\begin{proof}
		Write $j\equiv i+r\pmod t$ with $3\le r\le t-1$ and choose
		$w\in\out{D}{v}\cap A_j$. We replace the $r+1$ consecutive subwalks
		$P_i,\ldots,P_j$ by a walk from $x_{i-1}$ to $x_j$.

		Take a prefix of $P_i$ of positive length ending at $c$. All its arc
		heads lie in $A_i$. Append $P$ if it has positive length. Finally,
		take the arc $v\to w$ followed by a path from $w$ to $x_j$ in $D[A_j]$.
		The arc and the path form one subwalk with all arc heads in $A_j$,
		even if $w=x_j$ or $v\notin A_j$.

		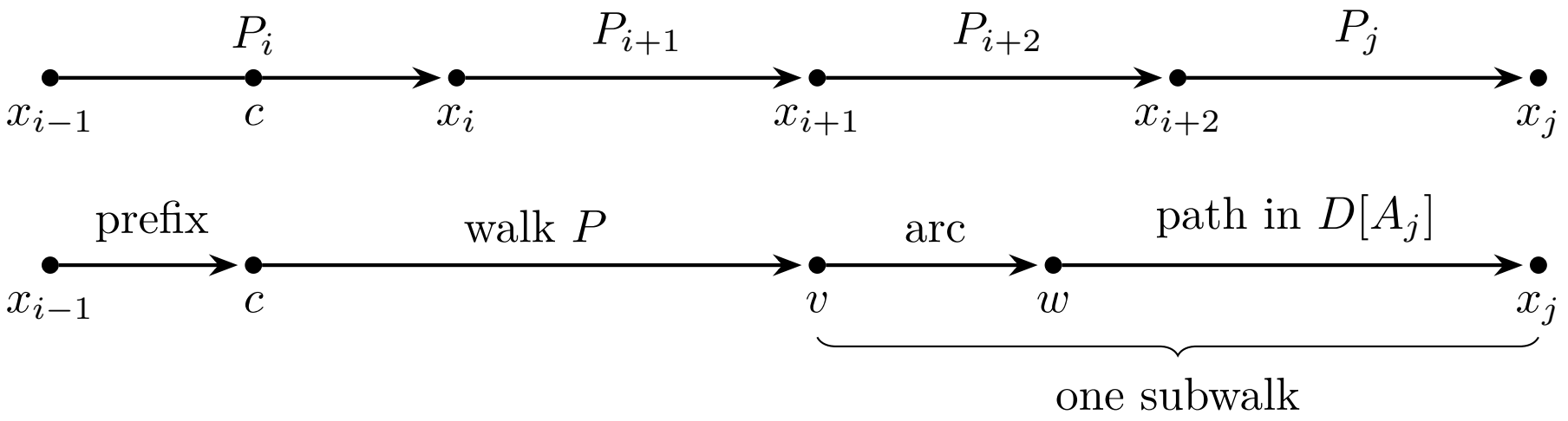
\begin{figure}[htb]
			\centering
			\begin{tikzpicture}[x=1cm,y=1cm,>=Stealth,thick,
				dot/.style={circle,fill=black,inner sep=1.32pt,outer sep=0pt},
				every node/.style={font=\small},
				part/.style={-{Stealth[length=2.2mm]},shorten >=1.5pt}]
				\node[dot,label=below:$x_{i-1}$] (a) at (0,0) {};
				\node[dot,label=below:$c$] (c) at (1.55,0) {};
				\node[dot,label=below:$x_i$] (b) at (3.1,0) {};
				\node[dot,label=below:$x_{i+1}$] (d) at (5.85,0) {};
				\node[dot,label=below:$x_{i+2}$] (e) at (8.6,0) {};
				\node[dot,label=below:$x_j$] (f) at (11.35,0) {};
				\draw (a)--(c);
				\draw[part] (c)--(b);
				\path (a)--node[above=1pt] {$P_i$} (b);
				\draw[part] (b)--node[above=1pt] {$P_{i+1}$} (d);
				\draw[part] (d)--node[above=1pt] {$P_{i+2}$} (e);
				\draw[part] (e)--node[above=1pt] {$P_j$} (f);
				\node[dot,label=below:$x_{i-1}$] (a1) at (0,-1.43) {};
				\node[dot,label=below:$c$] (c1) at (1.55,-1.43) {};
				\node[dot,label=below:$v$] (v) at (5.85,-1.43) {};
				\node[dot,label=below:$w$] (w) at (7.65,-1.43) {};
				\node[dot,label=below:$x_j$] (f1) at (11.35,-1.43) {};
				\draw[part] (a1)--node[above=1pt] {prefix} (c1);
				\draw[part] (c1)--node[above=1pt] {walk $P$} (v);
				\draw[part] (v)--node[above=1pt] {arc} (w);
				\draw[part] (w)--node[above=1pt] {path in $D[A_j]$} (f1);
				\draw[thin,decorate,decoration={brace,mirror,amplitude=4pt}]
				(5.85,-1.98)--(11.35,-1.98) node[midway,below=5pt] {one subwalk};
			\end{tikzpicture}
			\caption{The shortcut in Lemma~\ref{lem:shortcut} when $j=i+3$ and $v\ne c$.}
			\label{fig:shortcut}
		\end{figure}

		The replacement uses at most three subwalks (see Figure~\ref{fig:shortcut}).
		If $r=t-1$, then $x_j=x_{i-1}$ and the replacement itself is a closed
		walk of positive length. In every case the new decomposition has at most
		$t-(r+1)+3<t$ subwalks.
	\end{proof}

	Section~\ref{sec:paths} constructs paths satisfying the condition
	$\cl(S(P))\ne V$ in Lemma~\ref{lem:shortcut}.

	\section{Constructing a spanning out-forest}\label{sec:paths}

	Let $k$ be a positive integer and $Z\subseteq V$. Starting with $D-Z$,
	repeatedly delete a vertex of current out-degree less than $k$ until
	no such vertex remains. This procedure deletes all vertices of $D-Z$
	if and only if $D-Z$ contains no subdigraph of minimum out-degree at
	least $k$. Indeed, any nonempty remainder has minimum out-degree at
	least $k$. Conversely, if $H$ is a subdigraph of $D-Z$ with
	$\delta^+(H)\ge k$, the first vertex deleted from $H$ would still have
	at least $k$ out-neighbours in $H$, a contradiction.

	In Section~\ref{sec:lower} we construct digraphs in which this procedure
	exhausts $D-V(C)$ for every cycle $C$. For the upper bound we take
	$Z=V(C)$ for a closed walk $C$ as in~\eqref{eq:decomp}. If any vertices
	remain, they induce the desired subdigraph disjoint from $C$.
	Otherwise, the deletion order yields the paths needed in
	Lemma~\ref{lem:shortcut}. We construct them in a subdigraph $G$ in
	which every cycle meets $Z$ and each vertex loses at most $k-1$
	out-neighbours.

	\begin{lemma}\label{lem:forest}
		Let $Z$ be a nonempty subset of $V$ such that $D-Z$ contains no
		subdigraph of minimum out-degree at least $k$. There exist a set $Z\subseteq W\subseteq V$
		and a spanning subdigraph $G$ of $D[W]$ with the following properties.
		\begin{enumerate}
			\item $|\out{D}{u}\setminus\out{G}{u}|\le k-1,\quad u\in W$.
			\item The digraph $G-Z$ is acyclic.
			\item There is a spanning out-forest in $G$ with root set $Z$ such that,
			for each $v\in W\setminus Z$, the path $P$ from its root to $v$
			satisfies $\cl(S(P))\ne V$ in $D$ and
			\begin{equation}\label{eq:thin}
				S(P)\subseteq W\setminus Z,\qquad
				|\out{G}{u}\cap S(P)|\le 1,\quad u\in W.
			\end{equation}
		\end{enumerate}
	\end{lemma}

	\begin{proof}
		Order $V\setminus Z$ by the deletion procedure above. Form $D'$ from
		$D$ by deleting each arc of $D-Z$ whose tail precedes its head in
		this order. When a vertex is removed, it has at most $k-1$
		out-neighbours still present, so at most $k-1$ arcs are deleted at
		each tail. All arcs of $D'-Z$ point backwards in the deletion order.

		Let $W$ be the set of vertices reachable from $Z$ in $D'$, including
		$Z$ itself, and put $G=D'[W]$. No arc of $D'$ leaves $W$. Thus passing
		from $D'$ to $G$ deletes no further outgoing arcs at vertices of $W$.
		This proves \textup{(i)} and \textup{(ii)}.

		Define an order $\prec$ on $W$ by listing the vertices of $Z$ first
		in any order, followed by those of $W\setminus Z$ in reverse deletion
		order. Then $u\prec v$ for every arc $u\to v$ of $G$ with $v\notin Z$.
		Each $v\in W\setminus Z$ is reachable from $Z$ in $G$, so it has an
		in-neighbour in $G$. Choose its earliest in-neighbour as its parent.
		Since each parent precedes its child, tracing parents backwards always
		leads to $Z$. The chosen arcs form a spanning out-forest with root set $Z$.

		Let $P=(c,p_1,\ldots,p_\ell)$ be a path in this forest from a root $c$
		to a vertex outside $Z$. Since no arc of the forest enters $Z$, we have
		$S(P)\subseteq W\setminus Z$ and $c\prec p_1\prec\cdots\prec p_\ell$.
		If some $u\in W$ sends arcs in $G$ to both $p_a$ and $p_b$, where
		$1\le a<b\le\ell$, then
		\[
		u\prec p_a\preceq p_{b-1}.
		\]
		Thus $u$ is an earlier in-neighbour of $p_b$ than its parent $p_{b-1}$,
		a contradiction. This proves~\eqref{eq:thin}.

		Finally, to prove that $\cl(S(P))\ne V$, put
		\[
		T=(V\setminus W)\cup S(P).
		\]
		Since $T$ is disjoint from the nonempty set $Z$, it is proper.
		We include $V\setminus W$ in $T$ so that \textup{(i)} applies to
		every $u\in V\setminus T$. For each such $u$, we have
		$\out{G}{u}\subseteq W$ and hence $\out{G}{u}\cap T=\out{G}{u}\cap S(P)$.
		By \textup{(i)} and~\eqref{eq:thin},
		\begin{equation}\label{eq:credit}
			|\out{D}{u}\cap T|
			\le |\out{D}{u}\setminus\out{G}{u}|+|\out{G}{u}\cap S(P)|
			\le (k-1)+1=k.
		\end{equation}
		Thus $T$ is closed and $\cl(S(P))\subseteq T\ne V$, as required.
	\end{proof}

	\section{The upper bound}\label{sec:proof}

	The bound $4k$ in Theorem~\ref{thm:split} comes from the loss of at most
	$k-1$ outgoing arcs per vertex in Lemma~\ref{lem:forest} and the three
	exceptional indices in Lemma~\ref{lem:shortcut}.

	\begin{lemma}\label{lem:reduce}
		Let $\delta^+(D)\ge 4k$ and let $C$ be as in \eqref{eq:decomp}.
		If $D-Z$ contains no subdigraph of minimum out-degree at least $k$,
		then one can construct a closed walk with a decomposition of the
		form~\eqref{eq:decomp} into fewer than $t$ subwalks.
	\end{lemma}

	\begin{proof}
		If $t=1$, then $Z\subseteq A_0$ and $D-A_0$ is a subdigraph of $D-Z$
		with minimum out-degree at least $3k$, a contradiction. Thus $t\ge2$.
		Apply Lemma~\ref{lem:forest} to $Z$. By \textup{(i)}, the resulting
		digraph $G$ satisfies
		\begin{equation}\label{eq:loss}
			\delta^+(G)\ge 4k-(k-1)=3k+1.
		\end{equation}
		For each $v\in W$, let $c(v)$ be the root of the tree containing $v$
		in the out-forest of Lemma~\ref{lem:forest}. Choose $i=i(v)$ with
		$c(v)\in S(P_i)$. By Lemma~\ref{lem:forest}\textup{(iii)}, the path $P$
		from $c(v)$ to $v$ satisfies $\cl(S(P))\ne V$. This also holds for
		$v\in Z$, since then $c(v)=v$ and $S(P)=\varnothing$.

		At $v$, exclude every outgoing arc of $G$ that enters one of
		$A_i,A_{i+1},A_{i+2}$ from outside. By~\eqref{eq:closed}, each of these
		sets that omits $v$ contains at most $k$ out-neighbours of $v$.
		Thus, by~\eqref{eq:loss}, the number of excluded arcs at $v$ is at most
		\begin{equation}\label{eq:avoid}
			\sum_{\substack{h\in\{i,i+1,i+2\}\\v\notin A_h}}
			|\out{D}{v}\cap A_h|\le 3k < d_G^+(v).
		\end{equation}
		Thus at each vertex of $G$ we can select one of the remaining outgoing arcs.

		The selected arcs contain a cycle $Q$. Since $G-Z$ is acyclic, choose
		$z\in V(Q)\cap Z$ and $j$ with $z\in S(P_j)$. If $V(Q)\subseteq A_j$,
		then $Q$ itself satisfies~\eqref{eq:decomp} with just one subwalk.
		Otherwise, since $z\in A_j$, some arc $v\to w$ of $Q$ enters $A_j$
		from outside. For $i=i(v)$ we must have $j\notin\{i,i+1,i+2\}$,
		as otherwise this arc would have been excluded at $v$.
		Lemma~\ref{lem:shortcut} applied to the path from $c(v)$ to $v$
		now gives the desired walk.
	\end{proof}

	\begin{proof}[Proof of Theorem~\ref{thm:split}]
		Since $\delta^+(D)\ge4k$, $D$ contains a cycle. Start with any such
		cycle, taking each arc as one subwalk in~\eqref{eq:decomp} since every
		singleton is a proper closed set. For the current walk $C$, apply the
		deletion procedure of Section~\ref{sec:paths} to $D-Z$, where $Z=V(C)$.
		If no vertices remain, apply Lemma~\ref{lem:reduce} and repeat with the
		new walk. Since $t$ decreases strictly, eventually a nonempty subdigraph
		$H$ with $\delta^+(H)\ge k$ remains. A cycle in $D[Z]$ and $H$ give
		the required partition by Lemma~\ref{lem:extend}.

		\smallskip
		\noindent\emph{Running time.}
		There are at most $n$ subwalks initially and at most $n-1$ replacements.
		Each replacement creates at most three subwalks, counting a retained
		prefix as new. Thus fewer than $4n$ subwalks are created in total.
		Each has at most $n$ arcs, since it is a single arc, a prefix of an
		earlier subwalk, a forest path, a cycle or an arc followed by a path.

		Keep a cyclic doubly linked list of the subwalks and, for each vertex,
		a doubly linked list of its occurrences as an arc head. Link each
		occurrence to its position in its subwalk and conversely. Inserting
		or deleting a subwalk takes $O(n)$ time, hence $O(n^2)$ in total.
		Compute each closure $A_i$ once and store its membership array. A queue
		and incoming adjacency lists allow us to update the counts of
		out-neighbours in the growing set in $O(n+m)$ time per closure.

		In each iteration the nonempty occurrence lists identify $Z$ in $O(n)$
		time. The deletion procedure and the construction of $G$ and its
		out-forest take $O(n+m)$ time. One occurrence of $c(v)$ and two successor
		links identify $A_i,A_{i+1},A_{i+2}$ in constant time.
		Selecting the arcs requires at most three pairs of membership tests per
		arc. Finding $Q$, testing its vertices against $A_j$ and finding the paths
		in Lemma~\ref{lem:shortcut} take $O(n+m)$ time. A final cycle search in
		$D[Z]$ and degree updates to extend the partition take $O(n+m)$ time.
		With at most $n$ iterations, the total time is $O(n(n+m))$ and the
		space used is $O(n^2+m)$.
	\end{proof}

	\section{Lower bounds and directed girth}\label{sec:lower}

	Section~\ref{sec:proof} gives a cycle $C$ such that $D-V(C)$ contains a
	subdigraph of minimum out-degree at least $k$ whenever $\delta^+(D)\ge4k$.
	For $k\ge3$, we construct a digraph of constant out-degree $2k-2$
	with no such cycle. Its directed girth must be at least $k-1$. Indeed,
	deleting a cycle of length at most $k-2$ would leave a nonempty
	subdigraph of minimum out-degree at least $(2k-2)-(k-2)=k$.
	We show that every directed girth $g\ge k-1$ is possible.

	For $g\ge2$, let $F^{(g)}(k,1)$ denote the threshold $F(k,1)$
	restricted to digraphs of directed girth exactly $g$. If
	$\delta^+(D)\ge k+g$, deleting a shortest cycle leaves at least
	$k+1$ vertices, each of which loses at most $g$ out-neighbours.
	The remaining subdigraph has minimum out-degree at least $k$.
	Hence $F^{(g)}(k,1)\le k+g$.

	\begin{theorem}\label{thm:lower}
		For all integers $k\ge3$ and $g\ge2$, there exists a digraph of
		directed girth $g$ and constant out-degree \mbox{$k+\min\{g,k-1\}-1$}
		in which every cycle meets every subdigraph of minimum out-degree
		at least $k$. Consequently,
		\begin{equation}\label{eq:girth}
			k+\min\{g,k-1\}\le F^{(g)}(k,1)\le k+g.
		\end{equation}
		In particular, if $2\le g\le k-1$, then $F^{(g)}(k,1)=k+g$.
	\end{theorem}

	\begin{proof}
		Let $C$ be a cycle in a digraph $D$ of constant out-degree $d\ge k$.
		Colour $V(C)$ blue and apply the deletion procedure of Section~\ref{sec:paths}
		to $D-V(C)$, colouring each deleted vertex blue. Put $a=d-k+1$.
		For a remaining vertex with $b$ blue out-neighbours, the deletion
		condition $d-b<k$ is equivalent to $b\ge a$. Thus the final set $B$ of
		blue vertices satisfies
		\begin{equation}\label{eq:force}
			|\out{D}{v}\cap B|\ge a\quad\Longrightarrow\quad v\in B.
		\end{equation}
		By Section~\ref{sec:paths}, $B=V(D)$ if and only if $D-V(C)$ contains
		no subdigraph of minimum out-degree at least $k$.

		For the blue set to grow beyond a shortest cycle of length $g$, we need
		$a\le g$. In the construction below, each vertex at an internal node
		of a binary tree has $a$ out-neighbours at one child and $d-a$ at the
		other. For either child alone to supply $a$ blue out-neighbours, we need
		$d-a=k-1\ge a$. We take the largest $a$ satisfying both conditions, so
		\[
		a=\min\{g,k-1\},\qquad d=k+a-1.
		\]

		\smallskip
		\noindent\emph{The auxiliary digraph.}
		Anbalagan et al.~\cite{AHLNVW15} proved that there exists a finite
		digraph of directed girth at least $g$ in which every set of at most
		$a$ vertices has a common in-neighbour.
		Take a strongly connected component $H$ with no incoming arc from outside.
		Any common in-neighbour of a nonempty subset of $V(H)$ lies in $H$,
		so $H$ inherits this property. In particular, every vertex has an
		in-neighbour in $H$. Thus $|V(H)|\ge2$, and strong connectivity gives
		each vertex an out-neighbour in $H$.

		\smallskip
		\noindent\emph{The binary tree.}
		Given a set $U$ of at least $d$ vertices, we add new vertices, including
		a set $X$ of size $d$. We require $X\subseteq B$ whenever $|U\cap B|\ge a$.
		If $U\subseteq B$, all new vertices must be blue.

		Take a finite rooted binary tree with two children at each internal node
		and one leaf for each $a$-element subset of $U$. Assign $X$ to the root
		and $d$ fresh vertices to each other node. At a leaf
		labelled by $A$, each vertex assigned to the leaf sends arcs to all
		vertices of $A$ and to $d-a$ distinct vertices of $U\setminus A$.
		At each internal node, each vertex sends arcs to $a$ distinct vertices
		at the left child and $d-a$ distinct vertices at the right child.
		These are all the outgoing arcs of the new vertices.

		If $|U\cap B|\ge a$, some leaf has its label contained in $B$.
		All vertices at that leaf are blue by~\eqref{eq:force}. Since $d-a\ge a$,
		if all vertices at one child are blue, so are all vertices at its parent.
		Following the path to the root gives $X\subseteq B$. If $U\subseteq B$,
		the same argument applies to every leaf.

		\noindent\emph{Construction of $D$.}
		For each $x\in V(H)$ take a set $X_x$ of $d$ vertices, all these sets
		being pairwise disjoint. Fix an arc $p\to q$ of $H$ and add a cycle
		$C_0=(z_0,z_1,\ldots,z_{g-1},z_0)$ on $g$ new vertices. Put
		\[
		U_p=V(C_0)\cup\bigcup_{y\in\out{H}{p}}X_y,\qquad
		U_x=\bigcup_{y\in\out{H}{x}}X_y,\quad x\ne p.
		\]
		Each $U_x$ has at least $d$ vertices and is disjoint from $X_x$.
		Apply the binary tree construction to $U_x$ with $X_x$ assigned to
		the root. Use fresh vertices at all other nodes of all trees.
		Finally, add arcs from each $z_i$ to $d-1$ distinct vertices of $X_q$.
		The resulting digraph $D$ has no loops or parallel arcs, and every
		vertex has out-degree $d$.

		\smallskip
		\noindent\emph{Directed girth.}
		The only cycle avoiding all the sets $X_x$ is $C_0$. Indeed, arcs
		within a tree go from parent to child, every arc from a leaf ends
		in some $X_x$ or on $C_0$, and every arc leaving $V(C_0)$ ends in $X_q$.

		Let $C$ be any other cycle. Traverse $C$ and record $x$ each time a
		vertex of $X_x$ is visited. Consecutive indices $x,y$ in this cyclic
		sequence satisfy $x\to y$ in $H$. If the intervening path avoids $C_0$,
		it leaves the tree corresponding to $x$ through a leaf and enters
		$X_y\subseteq U_x$. If it meets $C_0$, only the tree corresponding
		to $p$ can send an arc to $C_0$, and the path must next enter $X_q$.
		This gives the arc $p\to q$.

		The recorded indices form a closed walk of positive length in $H$.
		It contains a cycle of length at least $g$. Thus $C$ meets at least
		$g$ distinct sets $X_x$ and has length at least $g$. Since $C_0$ has
		length $g$, the directed girth of $D$ is exactly $g$.

		\noindent\emph{Nonexistence of a $(k,1)$-partition.}
		Start with an arbitrary cycle $C$ of $D$ and let $B$ be the final
		set of blue vertices. By the first property of the binary trees,
		\[
		|U_x\cap B|\ge a\quad\Longrightarrow\quad X_x\subseteq B.
		\]
		To find $x$ with $|U_x\cap B|\ge a$, first suppose that $C=C_0$.
		Then $x=p$ suffices since $V(C_0)\subseteq U_p$ and $g\ge a$.
		Otherwise $C$ meets at least $g$ distinct sets $X_y$. Choose $a$ of
		these sets and one vertex of $C$ from each. Their indices have a
		common in-neighbour $x$ in $H$, so the chosen vertices all lie in $U_x$.
		In either case, $X_x\subseteq B$.

		For each arc $u\to v$ of $H$, we have $X_v\subseteq U_u$ and
		$|X_v|=d\ge a$. Thus $X_v\subseteq B$ implies $X_u\subseteq B$.
		Every vertex of $H$ has a path to $x$. Applying this implication
		backwards along such paths gives $X_y\subseteq B$ for every $y\in V(H)$.
		Each $z_i$ now has $d-1\ge a$ blue out-neighbours in $X_q$, whence
		$V(C_0)\subseteq B$ by~\eqref{eq:force}. Thus $U_y\subseteq B$ for every
		$y\in V(H)$. The second property of the binary trees gives $B=V(D)$.

		It follows that $D-V(C)$ contains no subdigraph of minimum out-degree
		at least $k$ for any cycle $C$. By the criterion in Section~\ref{sec:walks},
		$D$ has no $(k,1)$-partition. Hence $F^{(g)}(k,1)\ge d+1=k+a$,
		proving~\eqref{eq:girth}.
	\end{proof}

	For $k=2$ we use a regular tournament. More generally, for each
	$k\ge1$, let $D$ be the tournament on $\mathbb Z/(2k+3)\mathbb Z$
	in which $x$ sends arcs to $x+1,\ldots,x+k+1$. Every vertex has
	out-degree $k+1$. In a partition satisfying \eqref{eq:split}, we would
	have $k|R|\le\binom{|R|}{2}$, so $|R|\ge2k+1$. Since $D[B]$ contains
	a cycle, we would also have $|B|\ge3$, contradicting $|V|=2k+3$.
	Thus $F(k,1)\ge k+2$.

	\begin{proof}[Proof of Corollary~\ref{cor:bounds}]
		By Theorem~\ref{thm:split}, $F(k,1)\le4k$ for every $k\ge1$.
		The preceding tournament with $k=2$ gives $F(2,1)\ge4$.
		For $k\ge3$, Theorem~\ref{thm:lower} with $g=k-1$ gives
		\[
		F(k,1)\ge F^{(k-1)}(k,1)=2k-1.\qedhere
		\]
	\end{proof}

	\section{Local degree bounds and partitions into several parts}\label{sec:conseq}

	The proof of Theorem~\ref{thm:split} bounds the loss of out-neighbours at each vertex separately.

	\begin{corollary}\label{cor:local}
		Let $D$ be a nonempty digraph and let $f\colon V\to\mathbb Z_{>0}$
		satisfy $d_D^+(v)\ge 4f(v)$ for all $v\in V$. Then there exists a
		partition $V=R\sqcup B$ into nonempty sets such that
		\[
		|\out{D}{v}\cap R|\ge f(v),\quad v\in R,\qquad
		\delta^+(D[B])\ge 1.
		\]
	\end{corollary}

	\begin{proof}
		In~\eqref{eq:closed} and the definition of closure, replace $k$ by
		$f(u)$ at vertex $u$. Singletons are still closed, and each vertex
		$u$ outside a closed set has at least $3f(u)$ out-neighbours outside it.
		Reachability in the closure and Lemma~\ref{lem:shortcut} are unchanged.

		In $D-Z$, repeatedly delete a vertex $u$ of current out-degree less
		than $f(u)$. If no vertices remain, the proof of Lemma~\ref{lem:forest}
		gives \textup{(i)} with bound $f(u)-1$, and~\eqref{eq:thin} gives
		$(f(u)-1)+1=f(u)$ in~\eqref{eq:credit}. At each $v\in W$ the number
		of arcs excluded in~\eqref{eq:avoid} is at most
		\[
		3f(v)<3f(v)+1\le d_G^+(v).
		\]
		Thus the proof of Lemma~\ref{lem:reduce} again reduces $t$ in~\eqref{eq:decomp}.

		For a decomposition minimising $t$, the procedure must leave a
		nonempty set $R$ with
		$|\out{D}{v}\cap R|\ge f(v)$ for all $v\in R$. Reserve a cycle in
		$D[Z]$ for $B$. Add an unassigned vertex $v$ to $R$ whenever it has at
		least $f(v)$ out-neighbours in $R$. At termination every remaining
		vertex off the cycle has at least $d_D^+(v)-f(v)+1\ge1$ out-neighbours
		in $B=V\setminus R$.
	\end{proof}

	If $\delta^+(D)\ge4$, taking $f(v)=\lfloor d_D^+(v)/4\rfloor$ gives a partition with
	\[
	|\out{D}{v}\cap R|\ge \left\lfloor\frac{d_D^+(v)}4\right\rfloor,
	\quad v\in R,\qquad \delta^+(D[B])\ge1.
	\]

	For partitions into several parts, we can iterate Theorem~\ref{thm:split}
	when at most one $d_i$ exceeds $1$. Otherwise the key case is $F(2,2)$.
	Lochet~\cite{Loc18} showed that if $F(2,2)<\infty$, then
	$F(s,s)<\infty$ for every $s\ge1$.
	Under the same hypothesis, Christoph, Petrova and Steiner~\cite{CPS25}
	proved that $F(s,t)=\Theta(s+t)$ for all $s,t\ge1$.

	\begin{corollary}\label{cor:seq}
		We have
		\begin{equation}\label{eq:sequence}
			F(k,\underbrace{1,\ldots,1}_{r-1})\le 4^{r-1}k,\quad k\ge1,\quad r\ge1.
		\end{equation}
		If $r\ge 2$, $d_1\ge d_2\ge\cdots\ge d_r\ge 1$ and $d_2\ge 2$, then
		\[
		F(d_1,\ldots,d_r)<\infty\quad\Longleftrightarrow\quad F(2,2)<\infty.
		\]
	\end{corollary}

	\begin{proof}
		For $r=1$ we have $F(k)=k$. For $r\ge2$, apply
		Theorem~\ref{thm:split} with parameter $4^{r-2}k$ and then apply
		induction to the part of minimum out-degree at least $4^{r-2}k$.
		This proves~\eqref{eq:sequence}.

		If $d_2\ge2$, Lemma~\ref{lem:extend} applied to $V_1,V_2$ in~\eqref{eq:partition} gives
		$F(2,2)\le\max\{3,F(d_1,\ldots,d_r)\}$. Conversely, suppose that
		$F(2,2)<\infty$. Then $F(s,t)<\infty$ for all $s,t\ge1$~\cite{CPS25},
		which proves the case $r=2$. For $r\ge3$, let
		$M=F(d_1,\ldots,d_{r-1})<\infty$ by induction. If
		$\delta^+(D)\ge F(M,d_r)$, split $D$ into two parts of minimum
		out-degrees at least $M$ and $d_r$, respectively. The first part
		can then be partitioned according to $d_1,\ldots,d_{r-1}$. Thus
		\[
		F(d_1,\ldots,d_r)\le F(M,d_r)<\infty.\qedhere
		\]
	\end{proof}

	\pdfbookmark[1]{Declaration of AI use}{ai-use}
	\begingroup
	\hyphenpenalty=10000
	\noindent\paragraph{Declaration of AI use.} The authors used AI to develop
	and check proofs, construct examples, find related literature, and draft
	and revise the manuscript. The authors take full responsibility for the
	content of the paper.\par
	\endgroup

	\pdfbookmark[1]{References}{references}
	
\end{document}